\documentclass{svproc}
\usepackage{url}

\usepackage{hyperref}
\usepackage{type1cm}        
\usepackage{makeidx}         
\usepackage{graphicx}        

\usepackage{multicol}        
\usepackage[bottom]{footmisc}

\usepackage{newtxtext}       %
\usepackage[varvw]{newtxmath}       

\usepackage{bbm}
\usepackage{bm}
\usepackage{accents}

\def\balpha{{\boldsymbol{\alpha}}}
\newcommand{\bell}{\boldsymbol{\ell}}
\newcommand{\bx}{\boldsymbol{x}}

\newif\ifnotes\notestrue
\def\hnk#1{}

\def\hclem#1{}

\usepackage{bm}
\usepackage{siunitx}

\newcounter{algorithm}

\DeclareSymbolFont{bbold}{U}{bbold}{m}{n}
\DeclareSymbolFontAlphabet{\mathbbold}{bbold}

\begin{document}

\mainmatter              
\title{On Choosing Parameters for Kronecker Sequences}
\titlerunning{Parameters for Kronecker Sequences}  
%
\author{Nathan Kirk\inst{1} \and Christiane Lemieux\inst{2}
}
\authorrunning{Nathan Kirk and Christiane Lemieux} 
%
%
\institute{School of Mathematics and Statistics\\ University of St Andrews, United Kingdom\\
\email{nmk7@st-andrews.ac.uk},
\and
Department of Statistics and Actuarial Science\\ University of Waterloo, Canada
\email{clemieux@uwaterloo.ca}}

\maketitle            

\begin{abstract}
Kronecker sequences are among the simplest low-discrepancy constructions for quasi-Monte Carlo integration, yet their efficacy depends heavily upon the choice of the generating vector, a non-trivial task for which we study two alternatives. The first avoids the choice altogether: in extending the median-of-means method for Kronecker sequences, we show that in a Sobolev space of smoothness $s>1/2$, the median estimator attains a worst-case error of order $N^{-s+\varepsilon}$ with a probability that tends to one exponentially fast in the number $r$ of replicates, without the smoothness being known in advance. 
The second adapts component-by-component (CBC) construction, a standard tool for rank-1 lattices, to search for a single good Kronecker generator. 
Numerical experiments show that the median is preferred over the mean when the pool contains poor generators and that the error of the median-of-means method is comparable to the error when using an optimized CBC generator in the sample mean approximation.
\end{abstract}

\section{Introduction}

We consider the problem of approximating the integral of a function
$f:[0,1]^d \rightarrow \mathbb{R}$ using a quadrature rule formed
from weighted evaluations of $f$ at finitely many points. That is,
\begin{equation}
\label{eq:quadrature}
I(f) := \int_{[0,1]^d} f(\bx)\,\mathrm{d}\bx
\approx \frac{1}{N} \sum_{n=0}^{N-1} f(\bx_n),
\end{equation}
where the quadrature points
$\{\bx_0,\ldots,\bx_{N-1}\}$ belong to $[0,1]^d$.

This naturally raises the question of how best to choose the
quadrature points. One option is to select $N$ independent and
uniformly distributed random points, giving rise to the
Monte Carlo (MC) method. This guarantees that the right-hand
side of \eqref{eq:quadrature} is an unbiased estimator of $I(f)$.
However, the root-mean-square error decreases at a rate of only
$\mathcal{O}(N^{-1/2})$. As an alternative, quasi-Monte Carlo
(QMC) methods \cite{HICKKIRKSOR2025,DicPil10a}
can achieve faster convergence rates of
$\mathcal{O}(N^{-1+\varepsilon})$, for any $\varepsilon>0$,
under suitable regularity assumptions on $f$.
In QMC, the independent random points are replaced by so-called low-discrepancy (LD) point sets or sequences--deterministic constructions designed to provide a more
uniform coverage of the integration domain.

One of the simplest examples of an LD sequence, and the primary focus of this work, is the Kronecker sequence, dating back to the seminal work of H. Weyl \cite{Wey16}. A $d$-dimensional Kronecker sequence is constructed by taking successive multiples of a vector $\boldsymbol{\alpha}=(\alpha_1,\ldots,\alpha_d)
\in\mathbb{R}^d$ modulo one:
\[
\{n\boldsymbol{\alpha}\}_{n\geq 0},
\]
where $1,\alpha_1,\ldots,\alpha_d$ are linearly independent over $\mathbb{Q}$.

Kronecker sequences can be viewed as the irrational counterparts of extensible rank-1 lattice sequences \cite{DicEtal22a}, differing both in the generating vector (irrational rather than integer-valued) and in the ordering of the points (natural rather than radical inverse ordering). However, this construction merely shifts the original question: rather than choosing the quadrature points directly, we must now decide how to choose the generating vector $\boldsymbol{\alpha}$ to obtain an accurate approximation of $I(f)$.

\subsection{Median-of-Means in QMC}

As an alternative to designing LD constructions tailored to a specific class of functions, some authors have proposed randomly selecting the parameters defining such constructions \cite{GodaLEcuyer2022,GodaSuzukiMatsumoto2024}. The underlying idea is that, under an appropriate sampling mechanism, ``bad'' parameter choices leading to large integration errors occur with sufficiently small probability. Building on the work of Pan and Owen \cite{PanOwen2023,PanOwen2024}, it has been shown that taking the median of independently constructed QMC estimators can yield stronger probabilistic error guarantees than taking their arithmetic mean. Moreover, under suitable assumptions, the median estimator automatically adapts to the smoothness of the integrand \cite{GodaLEcuyer2022}, a property sometimes referred to as ``universal approximation'' \cite{GodaSuzukiMatsumoto2024}.

For Kronecker sequences, this approach avoids the need to explicitly identify a single well-performing generating vector $\boldsymbol{\alpha}$. Instead, we independently sample $r=2k+1$, $k\in\mathbb{N}$, generating vectors from a prescribed pool and take the median of the corresponding QMC estimates, thereby mitigating the effect of poor generator choices.

\subsection{Our Contribution}

\hclem{Revisit at the end}
In this work, we continue the line of research on median-based estimators for quasi-Monte Carlo integration. Specifically, we provide the first probabilistic numerical integration error bounds for extensible low-discrepancy constructions. Specifically, we show in Theorems \ref{thm:MedianKronFixedN}, \ref{thm:MedianKronExtensible} and \ref{thm:MedianKronRandomized} that a median-based estimator attains the optimal worst-case convergence rate with high probability for lifted Kronecker point sets, Kronecker sequences and shifted Kronecker sequences respectively. We complement these theoretical results with a comparative numerical study demonstrating that the median estimator can indeed match the performance of carefully constructed deterministic rules, thus providing a practical alternative to the often challenging task of identifying good generating vectors for Kronecker sequences.

\section{Background}

In this section we review bounds on the worst-case error when using Kronecker point sets for numerical integration over $[0,1]^d$. These bounds require us to first specify a space ${\cal F}$ of real-valued functions  over $[0,1]^d$, which for now is simply assumed to be a Banach space equipped with a norm $\|f\|$. We then consider the error of an approximation for $I(f)$ for $f \in {\cal F}$ given by
\[
Q_N(f,\boldsymbol{\alpha}) := \frac{1}{N}\sum_{n=0}^{N-1} f(\{n \boldsymbol{\alpha}\}).
\]
where $\boldsymbol{\alpha} \in \mathbb{R}^d$ is the Kronecker generator under study. That is, we review results providing an upper bound on the worst case error defined and denoted by
\[
e^{{\rm wor}} (Q_{N}(f,\boldsymbol{\alpha}); {\cal F}) := \sup_{f \in {\cal F},\|f\| \le 1} |Q_N(f,\boldsymbol{\alpha}) - I(f)|.
\]

\subsection{Earlier Results}

Haselgrove (1961) and Niederreiter (1978) study the error bound $|Q_N(f,\boldsymbol{\alpha}) - I(f)|$ for periodic functions $f$ with an absolutely convergent Fourier series, and whose Fourier coefficients decay sufficiently fast, at a rate captured by the parameter $s>1$. 
To define that set of functions formally, we first need to consider the Fourier expansion of $f$, given by $f(\bm x) = \sum_{\bm h \in \mathbb{Z}^d}
\hat{f}(\bm h)e^{2\pi\sqrt{-1} \bm h \cdot \bm x}$. A necessary condition for the absolute convergence of this Fourier series is that $f$ must be one-periodic over $[0,1]^d$ and in ${\cal L}^1$. The space, which we denote as ${\cal E}_s$, is the set of functions  for which 
there exists $C>0$ such that 
\[
 |\hat{f}(\bm h)| \le Cr(\bm h)^{-s}, \mbox{ for all } \bm h \in \mathbb{Z}^d,
\mbox{where }r(\bm h) = \prod_{j=1}^d \max(1,|h_j|).
\]

For a given $f \in {\cal E}_s$, we have the error bound \cite[p.~993]{Nie78}
\[
|Q_N(f,\boldsymbol{\alpha}) - I(f)| \le \frac{C}{2N}\sum_{{\bm 0} \neq \bm h \in \mathbb{Z}^d} |r(\bm h)|^{-s} \langle \bm h \cdot\boldsymbol{\alpha}\rangle^{-1},
\]
where  $\langle t \rangle$ is the shortest distance from some $t \in \mathbb{R}$ to an integer. 
In turn, this bound comes from the inequality
\[
|Q_N(f,\boldsymbol{\alpha}) - I(f)| \le \sum_{\bm 0 \neq \bm h \in \mathbb{Z}^d} |r(\bm h)|^{-s} \left| \sum_{n=0}^{N-1} e^{2\pi \sqrt{-1} \bm h \cdot (n\boldsymbol{\alpha})}\right|,
\]
which holds for both Kronecker and rank-1 lattices, but the exponential sum is much easier to handle in the case of rank-1 lattices.
For Kronecker lattices, the idea is to instead rely on
the bound 
\[
\left| \sum_{n=0}^{N-1} e^{2\pi \bm h \cdot (n\boldsymbol{\alpha})}\right|
 \le \frac{1}{2} \frac{1}{\langle \bm h \cdot\boldsymbol{\alpha} \rangle}.
\]
Intuitively, this tells us that the Kronecker generator should be chosen so that $\bm h \cdot\boldsymbol{\alpha}$ is far from integer values, especially for vectors $\bm h$ that are short according to the norm $r(\bm h)$. This idea is well aligned with the concept of {\em type} for a Kronecker generator, whose definition is recalled next \cite[Def.~5.1]{Nie78}.

\begin{definition}
\label{def:type}
For a real number $\beta$, an irrational point $\balpha \in \mathbb{R}^d$ is said to be of {finite type $\beta$} if $\beta$ is the infimum of all numbers $\sigma$ for which there exists a positive constant $c_0 = c(\balpha,\sigma)$ such that
\begin{equation}
\label{eq:alphatype}
r(\bm h)^{\sigma} \langle \bm h \cdot \balpha \rangle \ge c_0 \qquad \mbox{for all nonzero $\bm h \in \mathbb{Z}^d$.}
\end{equation}
If no such number $\sigma$ exists, then $\balpha$ is said to be of infinite type.
\end{definition}

It is common to refer to generators $\balpha$ of type 1 as 
{\em badly approximable points}, which can be constructed explicitly, as we discuss later. Note however that for $d>1$ these known constructions are such that $\beta=1$ is reached strictly as an infimum, i.e., the inequality in Definition \ref{def:type} does not hold for $\sigma=1$. With this definition at hand, we can now analyze the convergence rate of the error bound for any function $f \in {\cal E}_s$.

\begin{theorem}\cite[Thm 5.2]{Nie78}
\label{thm:BoundNie78}
If $\boldsymbol{\alpha}$ is of (finite) type $\beta$ and $s> \beta$, then for any $f \in {\cal E}_s$, $Q_N(f,\boldsymbol{\alpha}) - I(f) = O(1/N)$.  
\end{theorem}
As we can see, unfortunately the extra smoothness $s>1$ is not captured by this bound. The solution to this problem that is explored in \cite{Has61,Nie78,Van07} is to consider weighted Kronecker rules, i.e., approximations of the form $\sum_{n=0}^{N-1} w_n f(\{n\balpha\}).$ Rather than following this approach, in this work we instead leverage  recent results on Kronecker sequences obtained in \cite{DickEtal18}.

\subsection{Recent Results}

In \cite{DickEtal18}, they propose to use Besov spaces to study the worst-case integration error for both Kronecker and rank-1 lattices. For Kronecker lattices, they assume the generator is of the form {$\boldsymbol{\alpha} = (1/N,\alpha_1,\ldots,\alpha_{d-1})$}. Adding the first coordinate $1/N$ is akin to the definition of Hammersley point sets \cite{Nie92}, and is sometimes referred to as {\em lifted} point sets. Note that importantly this is a 'fixed $N$ setting'; here, $N$ is chosen in advance.

The specific space they consider, denoted $\accentset{\circ}{\mathbf{B}}^s_{p,\theta}$ contains one-periodic functions over $[0,1]^d$,
with an additional homogeneity assumption; they assume that $f$ is 0 on the boundaries of $[0,1]^d$. An essential property of the worst-case bounds obtained in  \cite{DickEtal18} that we use in this work is that the bound depends on the Zaremba index, to be defined shortly.
Unlike the result stated in Theorem \ref{thm:BoundNie78}, their worst-case error bound captures the smoothness of the space under consideration, which is an important property we use in this work.

That being said, in this work we restrict ourselves to the special case where $\theta = p = 2$ in $\accentset{\circ}{\mathbf{B}}^s_{p,\theta}$, which corresponds to a Sobolev space of order (or smoothness) $s > 1$ based on the ${\cal L}^2$ norm, with the additional restriction that functions are one-periodic and vanish on the boundary of $[0,1]^d$. We denote this space as ${\cal F}_s$ and define it formally as the set of functions vanishing on the boundaries of $[0,1]^d$ with square-integrable mixed partial derivatives up to order $s$,
and with norm 
\begin{equation}
\label{eq:normf}
\|f\| = \left(\sum_{\bell \in \mathbb{N}_0^d,|\bell|_{\infty} \le s} \int_{[0,1)^d} \left(\frac{\partial^{\bell}f(\bm x)}{\partial^{\ell_1} x_1 \ldots \partial^{\ell_d} x_d}\right)^2d \bm x \right)^{1/2}.
\end{equation}

Following \cite{DickEtal18}, the matrix $T$ defining the lifted Kronecker lattice point set has its last column given by $\boldsymbol{\alpha}$, the identity matrix on its lower-left $(d-1) \times (d-1)$ block, and is then simply padded with zeros for the first $d-1$ entries of the top row.
We can then write the estimator based on $P_N = \{\mathbf{x}_n = \{n \boldsymbol{\alpha}\},n=0,\ldots,N-1\}$ as
\[
Q_N(f,\boldsymbol{\alpha}) = \frac{1}{N} \sum_{n=0}^{N-1} f(\mathbf{x}_n)
= |\det(T)| \sum_{\bm x \in T(\mathbb{Z}_d) \cap [0,1]^d} f(\bm x)
\]
where $\boldsymbol{\alpha} = \left(1/N,\alpha_1,\ldots,\alpha_{d-1}\right)$.
The dual lattice of the lattice $\mathbb{X} = T(\mathbb{Z}^d)$ is defined as $\mathbb{X}^* = B(\mathbb{Z}^d)$, where $B=(T^{-1})^{\top}$.

For a given lattice $\mathbb{X}$, the Zaremba index is defined as
\hclem{should we use notation $\rho(N,\balpha)$? to make the dependence on $N$ more clear? In \cite{DickEtal18} the $\balpha$ in this notation refers to the $d-1$-dimensional vector that excluded $1/N$, which is probably why they add the ``$N$''}
\[
\rho(N,\balpha) = \inf_{\bm h \in \mathbb{X}^* \backslash \bm 0} r(\bm h).
\]
In other words, the Zaremba index of a lattice is the length of the shortest vector in its dual lattice, where the length of $\bm h$ is measured using the norm $r(\bm h)$.

Now that we have provided the required definitions, we can state the bound obtained in \cite{DickEtal18} for the set ${\cal F}_s$ with $s>1/2$: 
\[
e^{{\rm wor}} (Q_{N}(\boldsymbol{\alpha}); {\cal F}_s) = \sup_{f \in {\cal F}_s,\|f\|\le 1} |Q_{N}(\boldsymbol{\alpha})-I(f)|
\le {\cal D}_{{\cal F}_s}(P_N(\boldsymbol{\alpha})),
\]
where 
\begin{equation}
\label{eq:BoundDick18}
{\cal D}_{{\cal F}_s}(P_N(\boldsymbol{\alpha}))
= \frac{c_{d,s}}{\rho(N,\balpha)^{s}}(1+\log N)^{(d-1)/2}
\end{equation}
and $c_{d,s}>0$ is a constant that depends on $d$ and $s$ but not on $N$.

Because this worst-case error bound now captures the smoothness $s$, it provides us with a good rationale to attempt a median argument and thus amplify the guarantee provided by this bound. Before we do so, we need to design sets of generators  $\boldsymbol{\alpha}$ from which we can randomly pick generators and that guarantee $\rho(N,\balpha)$ is large enough, i.e., behaves as $O(N^{1-\epsilon})$. We discuss this in Section \ref{sec:search}.

\begin{remark}
The set ${\cal F}_s$ is smaller than ${\cal E}_s$. Indeed it can be shown \cite[Sect.~2.1]{DicEtal22a} that for $s>1/2$, $f \in {\cal F}_s$ requires to have 


\[
\sum_{\bm h \in \mathbb{Z}^d} r(\bm h)^{2s}|\hat{f}(\bm h)|^2 < \infty
\]
whereas to belong in ${\cal E}_s$ we only ask for $|\hat{f}(\bm h)| \le C r(\bm h)^{-s}$, i.e., it requires the ${\cal L}^{\infty}$ norm of $r(\bm h)^{s}|\hat{f}(\bm h)|$ to be finite instead of the ${\cal L}^2$ norm. Functions in ${\cal F}_s$ are also assumed to vanish on the boundaries of $[0,1]^d$, but this assumption is easier to handle, as we will see in Section \ref{sec:median}.
\end{remark}

Related bounds based on the Zaremba index have been obtained for rank-1 lattices by Hickernell \cite{vHIC98c}. In particular, the logarithmic factor in (4) can be avoided at the expense of considering a more restrictive function space with norm $\|f\|_{s,1}=\|r(\mathbf{h})^s\hat{f}(\mathbf{h})\|_1$.

\section{Search Space for Kronecker Generators}
\label{sec:search}

Despite the long history of Kronecker sequences in the theory of
uniform distribution, relatively few systematic approaches to the
selection of the generating vector $\boldsymbol{\alpha}$ have been
developed. Various choices have appeared sporadically throughout
the literature, including the classical Richtmyer construction
based on square roots of distinct prime numbers
\cite{Richtmyer1951}, constructions motivated by algebraic
number theory and Diophantine approximation
\cite{Nie78}, and other ad hoc ideas such as \cite{chen03}. \hnk{include other sporadic references}
Although these choices are often theoretically motivated, the
selection of a particular generating vector for practical QMC
applications remains somewhat heuristic. In particular, such
constructions are not typically obtained by 
optimizing
a prescribed measure of distribution quality or integration
error: a rare exception is \cite{Has61}. This contrasts with the extensive literature on systematic
construction algorithms for rank-1 lattices and digital nets.

\hclem{add blurb about how to use the \cite{DickEtal18} bound for both median and fixed parameter setting}

\subsection{A framework to search for Kronecker generators}

We consider estimators obtained by taking the median of $r$ Kronecker-based estimators of fixed size $N$, with generators $\boldsymbol{\theta}$ randomly chosen from the set
\[
\mathbb{W}_{N,k}^d = \left\{\boldsymbol{\alpha} = \left(1/N,\alpha_1,\ldots,\alpha_{d-1}\right): \alpha_j \in W_k, j=1,\ldots,d-1, \mbox{with $\balpha$ $\mathbb{Q}$-indep.}\right\}
\]
where $W_k$ is a finite set of positive irrationals $\alpha$ whose continued fraction expansion $\alpha =[a_0;a_1,a_2,\ldots ]$ satisfies $ a_i \le k$ for all $i \ge 1$, among other conditions. 
Here the notation 
$\alpha = [a_0;a_1,a_2,\ldots ]$ denotes the irrational number
\[
\alpha = a_0 + \frac{1}{a_1+ \frac{1}{a_2+\frac{1}{a_3 + \ldots}}}
\]
The condition written as ``$\boldsymbol{\alpha}$ $\mathbb{Q}$-indep'' means we require $1,\alpha_1,\ldots,\alpha_{d-1}$ to be independent over the rationals $\mathbb{Q}$. This condition, along with $W_k$ containing only algebraic irrationals, implies $(\alpha_1,\ldots,\alpha_{d-1})$ is of type 1, as per Definition \ref{def:type}. 
%


\hclem{MAIN COMMENT: we need to add details about these sets and how to make sure they are of type 1 and linearly independent over the rationals. Zhihao has worked this out.}

For example, we can take $W_k$ to be the set of the first $k$ {\em metallic ratios}, i.e.,
\[
W_k^{(1)} = \{S_h  = [h;h,h,\ldots], 1 \le h \le k\}.
\]
\hclem{would need to make sure we choose distinct $h$ when building a multidimensional vector; note $h^2+4$ is automatically not a perfect square}
We note that $S_h$ is the positive root of $x^2 - hx-1=0$.
Another alternative would be to choose a set of periodic continued fractions, i.e., taking
\[
W_{k,L}^{(2)} = \{ \alpha = [a_0; \overline{a_1,a_2,\ldots,a_L}], a_i \le k,1 \le i \le L\}.
\]
\hclem{can use this and argue we use the rational approximation defined by 
$[a_0; a_1,a_2,\ldots,a_L]$ where $L$ is chosen large enough that the difference between this rational and $\alpha$ is within machine precision}
\hclem{also need to make sure corresponding discriminants are distinct amongst coordinates; can do this in principle using result that gives the quadratic equation for which this is a root, i.e., find the squarefree part $d$ of the discriminant $(p_{L_1}-q_{L-2})^2+4p_{L-2}q_{L-1}$ where $p_{L-2}/q_{L-2}$ and $p_{L-1}/q_{L-1}$ are the two $(L-2)$th and $(L-1)$th convergents}

Yet another option is to define $W_k$ as
\[
W_{k,c}^{(3)} = \{\alpha: \alpha^2 - p \alpha -q = 0, p \in \{1,\ldots,k\},q \in \{1,\ldots,c\}, \alpha > 0 \}.
\]
All three sets $W_k^{(1)}$, $W_{k,L}^{(2)}$ and $W_{k,c}^{(3)}$ are of finite size and their elements are quadratic irrationals. We do not claim that these choices are optimal; rather, they are motivated by previous work (see, for example, \cite{kirklemwiart2025}), and their key property is their independence from $N$, which will allow us to use them for extensible constructions as well.

\section{Median-based Estimator with Kronecker Sequences}
\label{sec:median}

As mentioned earlier in the text, median-based estimators for QMC integration have recently been introduced in order to avoid the need for any knowledge of the integrand, e.g., the smoothness, and thus the need to find a LD point set with the desired properties, while still attaining a desired convergence rate of the worst-case error with a high probability \cite{PanOwen2023,PanOwen2024,GodaLEcuyer2022,GodaSuzukiMatsumoto2024,rGOD25b}.

The rest of this section is divided in two: firstly, we consider median-based estimators built from lifted Kronecker point sets for fixed $N$. We then move on to study those built from Kronecker sequences and are thus extensible in $N$.

\subsection{Fixed-$N$ Setting}

We first work with approximations of the form $Q_N(f,\boldsymbol{\alpha}) = \frac{1}{N} \sum_{n=0}^{N-1} f(\mathbf{x}_n)$
where $\mathbf{x}_n = \{n \boldsymbol{\alpha}\}$ and $\balpha = (1/N,\alpha_1,\ldots,\alpha_{d-1})$. A median-based estimator is of the form 
\begin{equation}
\label{eq:median}
M_{N,d,r} = 
{\rm median} (Q_N(f,\boldsymbol{\alpha}_1),\ldots,Q_N(f,\boldsymbol{\alpha}_r))
\end{equation}
where the $\boldsymbol{\alpha}_1,\ldots,\boldsymbol{\alpha}_r$ are chosen independently and randomly from the set $\mathbb{W}_{N,k}^d$ for some integer $k>0$ (with replacement). In what follows, we assume the set $\mathbb{W}_{N,k}^d$ is constructed so that each of its elements $(\alpha_1,\ldots,\alpha_{d-1})$ are of type 1. The previous section provides explicit examples of such sets.

As mentioned above, 
we work with the Sobolev space of one-periodic functions of order $s>0$ (that vanish on the boundaries of $[0,1]^d$), denoted ${\cal F}_s$.

We now present a result similar to \cite[Theorem 2.5]{GodaLEcuyer2022} and \cite[Thm 3.2]{vLEC26a} but for Kronecker-based lattices.

Before stating the result, we give an overview of what is needed to obtain a result of this type, following the approach outlined in \cite{vLEC26a}.  

We first need a bound on the worst-case error
\begin{equation}
\label{eq:GenericWceF}
e^{{\rm wor}} (Q_{N}(\boldsymbol{\alpha}); {\cal F}_s) = \sup_{f \in {\cal F}_s,\|f\|\le 1} |Q_{N}(\boldsymbol{\alpha})-I(f)|
\le {\cal D}_{{\cal F}_s}(P_N(\boldsymbol{\alpha})),
\end{equation}
which is precisely what \eqref{eq:BoundDick18} provides.

Secondly, we must find a bound $b(N)$ on the average value of this discrepancy measure ${\cal D}_{{\cal F}}(P_N(\boldsymbol{\alpha}))$ over the set $\mathbb{W}^d_{N,k}$  from which we randomly sample $\bm \alpha$ to define the median estimator. (Following the framework from \cite{vLEC26a}, this corresponds to their Eq.(20).) This is established using known results on Kronecker sequences, which are also discussed in \cite{DickEtal18}. The precise version we need is presented in Lemma \ref{lem:averWce}. 

\begin{lemma}
\label{lem:averWce}
Let $Y_{s,j} = {\cal D}_{{\cal F}_s}(P_N(\boldsymbol{\alpha}_j))$.
The expected value of $Y_{s,j}$ over the sampling space $\mathbb{W}^d_{N,k}$ satisfies the bound
\[
\frac{c_{d,s}}{\left|\mathbb{W}^d_{N,k}\right|} \sum_{\boldsymbol{\alpha}_j \in \mathbb{W}^d_{N,k}} Y_{s,j}
\le b(N)
\]
with $c_{d,s}$ coming from \eqref{eq:BoundDick18} and $b(N)$ satisfying
\[
b(n) \le \begin{cases}
k_d N^{-s} (\log N)^{0.5} & \mbox{ if } d= 2\\
k_{d,\delta}^{'} N^{-(s-\delta)}(\log N)^{(d-1)/2} & \mbox{ if }d \ge 3
\end{cases}
\]
for any $\delta>0$, where $k_d = c_0' c_3 c_{d,s}$, 
\[
c_3 = 2^{d+1} \left(\sum_{\ell=0}^{\infty} \binom{\ell+d-1}{\ell} 2^{2(\frac{1}{2}-s)\ell}\right)^{1/2}
\]
and $c_0' = \min_{\boldsymbol{\alpha}_j \in \mathbb{W}^d_{N,k}} (1,c_{0,\boldsymbol{\alpha}})$ with 
$c_{0,\boldsymbol{\alpha}}$  such that \eqref{eq:alphatype} holds with $c_0 = c_{0,\boldsymbol{\alpha}}$
and $\sigma = 1$. For $d \ge 3$, $k'_{d,\delta}=c_3 c_{0,\delta}'c_{d,s}$ where
$c_{0,\delta}=\min_{\boldsymbol{\alpha}_j \in \mathbb{W}^d_{N,k}}(1,c_{0,\delta,\boldsymbol{\alpha}})$
and $c_{0,\delta,\boldsymbol{\alpha}}$ is such that \eqref{eq:alphatype} holds with $c_0 = c_{0,\delta, \boldsymbol{\alpha}}$
and $\sigma = 1+\delta$.
\end{lemma}

Thirdly, we use Markov's inequality and Lemma 2.3 from \cite{vLEC26a} to obtain the concentration inequality for the median (see also Eqns. (22) and (23) in \cite{vLEC26a} for a more explicit version of the concentration inequality in the QMC/RQMC setting.) Putting it all together, we obtain the following theorem.  

\begin{theorem}
\label{thm:MedianKronFixedN}
Let $N \ge 2$ be an integer, $r>0$ be an odd integer, and $\boldsymbol{\alpha}_1,\ldots,\boldsymbol{\alpha}_r$ be chosen independently and randomly from the set $\mathbb{W}^d_{N,k}$ for some integer $k>0$ (with replacement). Then for any $\eta \in (0,1/2)$ and $s >1/2$, the worst-case error of the median estimator
$M_{N,d,r}$ over the Sobolev space ${\cal F}_s$ of one-periodic functions obeys the following bound: 
\hclem{since we have the $\delta$ in the exponent of $N$, could get rid of the $\log N$ part}
\hnk{restated without log} 
there exists $C_{d,s,\varepsilon, W_k} > 0$ such that $$e^{{\rm wor}} (M_{N,d,r}; {\cal F}_s) \le \frac{C_{d,s,\varepsilon, W_k}}{\eta}  N^{-s+\varepsilon}$$ for every $\varepsilon > 0$ with probability at least $1 - \eta(4\eta(1-\eta))^{(r-1)/2}$.
\end{theorem}

We first prove Lemma \ref{lem:averWce}.
\begin{proof}
(Lemma \ref{lem:averWce}.)
Following the steps in the proof of \cite[Thm 12]{DickEtal18}, we get
\[
\frac{1}{\left|\mathbb{W}^d_{N,k}\right|} \sum_{\boldsymbol{\alpha}_j \in \mathbb{W}^d_{N,k}} Y_{s,j}
\le \frac{c_3}{\left|\mathbb{W}^d_{N,k}\right|} (1+\log N)^{(d-1)/2}
\sum_{\boldsymbol{\alpha}_j \in \mathbb{W}^d_{N,k}} \rho(N,\boldsymbol{\alpha}_j)^{-s}
\]

In the case $d=2$, if $\mathbb{W}^d_{N,k}$ only contains vectors $\boldsymbol{\alpha}$ such that $\alpha_1$ is badly approximable, i.e., of type 1 then  $\rho(\mathbb{X}_j) \ge c_0' N$ where $c_0' = \min(1,c_0)$  for all $1 \le j \le r$. Therefore in this case,
\[
\frac{1}{\left|\mathbb{W}^d_{N,k}\right|} \sum_{\boldsymbol{\alpha}_j \in \mathbb{W}^d_{N,k}} Y_{s,j} \le k_d \frac{(\log N)^{1/2}}{N^s}.
\]

In the case where $d \ge 3$, a similar approach is taken, but in this case the lower bound on $\rho(\mathbb{X}_j)$ when $(\alpha_1,\ldots,\alpha_{d-1})$ is of type 1 is not quite as good as in the $d=2$ case, as it is given by (see remarks before \cite[Thm 21]{DickEtal18}):
 \[
 \rho(\mathbb{X}_j) \ge c_{\delta'}N^{1-\delta'}, \mbox{ for any } \delta'>0.
 \]

 So in this case the bound for the average value of $Y_{s,j}$  is instead given by 
 \[
\frac{1}{|\mathbb{W}^d_{N,k}|} \sum_{\boldsymbol{\alpha}_j \in \mathbb{W}^d_{N,k}} Y_{s,j}
\le k_d'\frac{(\log N)^{(d-1)/2}}{N^{s-\delta}}.
 \]
\end{proof}

\begin{proof}
(Theorem \ref{thm:MedianKronFixedN}.)
As per the above description, we make use of the upper bound on the worst-case error given in 
\eqref{eq:BoundDick18} and Lemma \ref{lem:averWce}, which allow us to follow the framework provided in 
\cite[Sect.~2.2]{vLEC26a} to get their bound (23), which here amounts to having
$$e^{{\rm wor}} (M_{N,d,r}; {\cal F}_s) \le b(N)/\eta$$
hold with probability at least $1 - \eta(4\eta(1-\eta))^{(r-1)/2}$, where $b(N)$ is given in Lemma \ref{lem:averWce}. Thus the constant $C_{d,s,\varepsilon, W_k}$ is simply $k_{d,\delta}^{'}$ (or $k_d$ in the $d=2$ case) multiplied by the constant $g_{d,\varepsilon}$ such that $(1+\log N)^{(d-1)/2} \le g_{d,\varepsilon} N^{\varepsilon}$ for all $N \ge 2$.
\end{proof}

\subsection{Median Estimator for Sequences}

In the previous set-up, the number of points $N$ was fixed. We now extend Theorem \ref{thm:MedianKronFixedN} to the case where we want to use a Kronecker sequence without fixing {\em a priori} the number of points used to construct the estimator. This way, if the error is deemed too large, we can keep adding points to decrease the error.

In this setup, the median-based estimators for different values of $N$ are obtained by drawing {\em once} the $r$ generators $\boldsymbol{\alpha}_1,\ldots,\boldsymbol{\alpha}_r$.

In order for the previously obtained bounds to be easily transferable to this setup, we need to ensure these random generators $\boldsymbol{\alpha}_j$ are drawn from a (finite) set that does not depend on $N$. This is easily achieved by replacing the set $\mathbb{W}_{N,k}^d$ by
\[
\mathbb{W}_k^d = \left\{\boldsymbol{\alpha}=\left(\alpha_1,\ldots,\alpha_d\right): \alpha_j \in W_k,j=1,\ldots,d, \mbox{ with $\boldsymbol{\alpha}$  $\mathbb{Q}-$indep.}\right\}
\]
where $W_k$ can be either one of our previously defined sets $W_k^{(1)}$, $W_{k,L}^{(2)}$, $W_{k,c}^{(3)}$, among other choices. 


With this modification, we can apply the fixed-$N$ results to this sequence set up by defining $\tilde{f}: [0,1]^{d+1} \rightarrow \mathbb{R}$ so that
$\tilde{f}(x_1,x_2,\ldots,x_{d+1}) = f(x_2,\ldots,x_{d+1})$.
It is easy to see that $\|\tilde{f}\| = \|f\|$ since 
the partial derivatives $\partial^{\bell} \tilde{f}$ with $\bell=(\ell_1,\ldots,\ell_{d+1})$ are 0 when $\ell_1 > 0$ and are equal to $\partial^{\tilde{\bell}} f$ when $\ell_1 = 0$, where $\tilde{\bell}=(\ell_2,\ldots,\ell_d)$. We can then
write the estimator based on the $N$ first points of the sequence $\{\{n\boldsymbol{\alpha}\},n=0,1,2,\ldots,\}$ as
\begin{align*}
Q_N(f,\boldsymbol{\alpha})  &= \frac{1}{N} \sum_{n=0}^{N-1} 
f\left(\{n\boldsymbol{\alpha}\}\right)
= \frac{1}{N} \sum_{n=0}^{N-1} \tilde{f}\left(\frac{n}{N},\{n\alpha_1\},\ldots,\{n\alpha_d\}\right)
= Q_N\left(\tilde{f},\left(\frac{1}{N},\balpha\right)\right).
\end{align*}
Using this equivalence, we can directly apply the result stated in Theorem \ref{thm:MedianKronFixedN}  but with $d-1$ replaced by $d$. That is, we get the following result.

\begin{theorem}\label{thm:MedianKronExtensible}
Let \(r>0\) be an odd integer, and let 
\(\boldsymbol{\alpha}_1,\ldots,\boldsymbol{\alpha}_r\) be chosen independently
and randomly from \(\mathbb{W}_k^d\) for some integer $k>0$ with replacement. Then, for every
\(N\ge 2\), \(\eta\in(0,1/2)\), \(s>1/2\), and \(\varepsilon>0\), there exists
\(C_{d,s,\varepsilon,W_k}>0\) such that
\[
e^{\rm wor}(M_{N,d,r};{\cal F}_s)
\le
\frac{C_{d,s,\varepsilon,W_k}}{\eta}N^{-s+\varepsilon}
\]
with probability at least
$1-\eta(4\eta(1-\eta))^{(r-1)/2}.$

\end{theorem}

The proof of Theorem \ref{thm:MedianKronFixedN} carries over, with the only changes being the replacement of $\mathbb{W}_{N,d}^k$ by $\mathbb{W}_d^k$ and the $d-1$ being replaced by $d$.

\subsection{Randomized Kronecker sequence}\label{sec:randomised_kron_thm}

So far we have worked with deterministic estimators based on a fixed Kronecker point set or sequence. We now want to consider randomized estimators obtained by applying a random shift modulo 1 \cite{CraPat76}, which is the main randomization method used for lattices.
That is, we consider estimators of the form
\[
\tilde{Q}_N(f,\boldsymbol{\alpha},\bm v) = \frac{1}{N} \sum_{n=0}^{N-1}f(\{n\balpha +\bm v\})
\]
where $\bm v \sim U([0,1]^d)$ is a random shift, and thus $\tilde{Q}_N(f,\boldsymbol{\alpha},\bm v)$ is an unbiased estimator of $I(f)$.

From the bound \eqref{eq:BoundDick18}, 
it should be clear that as long as we can prove that if $f \in {\cal F}_s$ with $\|f\| \le 1$ then $f_{\bm v} \in {\cal F}_s$ with $\|f_{\bm v}\| \le 1$, where
\[
f_{\bm v}(\bm x) = f(\{\bm x + \bm v\}) -f(\bm v),
\]
then the results obtained in the previous sections also apply to $\tilde{Q}_N(f,\boldsymbol{\alpha},\bm v)$ because
\[
\tilde{Q}_N(f,\boldsymbol{\alpha},\bm v) = \frac{1}{N}\sum_{n=0}^{N-1}f_{\bm v}(\{n \balpha \}) + f(\bm v) = Q_N(f_{\bm v},\balpha)+f(\bm v).
\]

To do so, we need to say more about the norm $\|f\|$. Our assumption on ${\cal F}_s$ implies that \cite[Sect.~4.3]{vHIC98c}, \cite{DicEtal22a} the norm \eqref{eq:normf}
is equivalent to using the norm
\[
\left(\sum_{\bm h \in \mathbb{Z}^d} ((r(\bm h))^{2s} \hat{f}(\bm h))^2 \right)^{1/2}.
\]
By the properties of the Fourier transform, we have that $|\hat{f_{\bm v}}(\bm h)|^2 = |\hat{f}(\bm h)|^2$, which implies that $\|f\| = \|f_{\bm v}\|$. 
We also have that 
$$\tilde{Q}_N(f,\balpha,\bm v) - I(f) = \frac{1}{N}\sum_{n=0}^{N-1}f_{\bm v}(\{n \balpha \}) +f(\bm v)- (I(f_{\bm v})+f(\bm v)) = Q_N(f_{\bm v}) -I(f_{\bm v}).$$
Hence
\[
\sup_{f \in {\cal F}_s,\|f\| \le 1} |\tilde{Q}_N(f,\balpha,\bm v) - I(f)|
=
\sup_{f_{\bm v} \in {\cal F}_s,\|f_{\bm v}\| \le 1} | Q_N(f_{\bm v},\balpha)- I(f_{\bm v})| \le {\cal D}(P_N(\balpha)).
\]
Hence the approach used in the deterministic case also works here and yields:

\begin{theorem}\label{thm:MedianKronRandomized}
\hclem{this shows that the norm given as the $L_2$ norm of the sum of the partial derivatives of order up to $s$ (from Sobolev definition) can also be written in terms of the Fourier coefficients. The latter representation makes it easier to then show that the norm is essentially shift invariant.} 
\hclem{Here we have the extra slight complication that in \cite{DickEtal18} they assume not only $f$ is 1-periodic but is 0 on the boundary of the unit cube. Not sure if it matters, but if we want to preserve this property we would need to translate $f$ accordingly.}
\hclem{TODO: show that the use of $g_v$ instead of $f$ gives the same Fourier coefficients, up to a constant, where $g_v = f(\{x+v\})-f(v)$}
\hnk{further tidy up}
Let \(r>0\) be an odd integer, and let
\(\boldsymbol{\alpha}_1,\ldots,\boldsymbol{\alpha}_r\) be chosen independently
and randomly from the set \(W_k^d\) for some integer \(k>0\) (with replacement).
Let \(\bm v\) be chosen uniformly at random from \([0,1]^d\). Then, for every \(N\ge 2\), \(\eta\in(0,1/2)\), \(s>1/2\), and
\(\varepsilon>0\), there exists a constant
\(C_{d,s,\varepsilon,W_k}>0\) such that the worst-case error of the
median estimator
\[
M_{N,d,r}
=
\operatorname{median}
\bigl(
\widetilde Q_N(f,\boldsymbol{\alpha}_1,\bm v_1),
\ldots,
\widetilde Q_N(f,\boldsymbol{\alpha}_r,\bm v_r)
\bigr)
\]
over the Sobolev space \({\cal F}_s\) of one-periodic functions satisfies
\[
e^{\mathrm{wor}}(M_{N,d,r};{\cal F}_s)
\le
\frac{C_{d,s,\varepsilon,W_k}}{\eta}
N^{-s+\varepsilon},
\]
with probability at least $1-\eta\bigl(4\eta(1-\eta)\bigr)^{(r-1)/2}$.
\end{theorem}

\section{Fixed-Parameter Approach}

Another approach relevant to the construction of Kronecker sequences, but to the best of the authors' knowledge unexplored in this context, is the component-by-component (CBC) construction of generating vectors for integration lattices \cite{SloanKuoJoe2002,Kuo2003}. This greedy algorithm constructs the generating vector sequentially, selecting each component by minimizing a suitable worst-case error criterion in a weighted function space while keeping the previously selected components fixed. Despite their greedy nature, CBC algorithms can achieve essentially optimal convergence rates in several such function spaces while substantially reducing the computational cost of the construction.

In this section, we present our approach for finding good generating vectors, i.e., vectors that minimize the shift-averaged squared worst-case error in a {\em weighted} Sobolev space of smoothness $s=1$. This quantity is given 
by \cite{vHIC02a}:
\begin{equation}
\label{eq:wceFixedParam}
\left(e^w_{1,\boldsymbol{\gamma}}\right)^2 = -1 + \frac{1}{N^2} 
\sum_{i,l=1}^N \prod_{j=1}^d 
\left(1+\gamma_j^2 B_2(\{u_{ij}-u_{lj}\})\right),
\end{equation}
where $B_2$ is the second Bernoulli polynomial, and $\gamma_1,\ldots,\gamma_d >0$ are weights.

For integration lattices, the computational cost of evaluating this expression can be reduced from $O(N^2d)$ to $O(Nd)$ by exploiting the group structure of the underlying lattice.  Although finite Kronecker point sets do not generally possess this group structure, we can achieve the same reduction in computational cost by exploiting the fact that the summands depend only on the difference between the point indices. Specifically, we have the identity
$
e^w_{1,\boldsymbol{\gamma}} = (-1 + g(0)/N
+2\sum_{k=1}^{N-1}(N-k)g(k)/N^2)^{0.5},
$
where $g(k) = \prod_{j=1}^d \left(1+\gamma_j^2 B_2(\{k\alpha_j\})\right).$
The CBC construction is made more feasible by this computational cost reduction and then proceeds by selecting the components of $\balpha$ sequentially. At the $j^{th}$ step, the component $\alpha_j$ is chosen from a prescribed candidate set so as to minimize the squared worst-case error in dimension $j$, with the previously selected components $\alpha_1,\ldots,\alpha_{j-1}$ held fixed.

\section{Numerical Experiments}\label{sec:numerical_experiments}

We conclude with a numerical study designed to answer three questions:
(i) how does the median compare to the usual RQMC mean-of-means approach when generators are drawn randomly;
(ii) how does the answer depend on the pool from which the generators are drawn; and
(iii) how does the median of randomly drawn generators compare with a single generating vector obtained by CBC search?

\subsection{Experimental Protocol}\label{sec:protocol}

\paragraph{Estimators.}
For a given pool, each replication draws $r$ generators $\boldsymbol{\alpha}_1,\dots,\boldsymbol{\alpha}_r$ independently and uniformly (with replacement), together with $r$ independent shifts $\boldsymbol{v}_1,\dots,\boldsymbol{v}_r \sim U([0,1)^d)$, and computes the randomly shifted Kronecker estimates $\widetilde{Q}_N(f,\boldsymbol{\alpha}_j,\boldsymbol{v}_j)$, $j=1,\dots,r$, of Section \ref{sec:randomised_kron_thm}. From these $r$ estimates we form
\[
  M_{N,d,r} = \operatorname{median}_{1\le j\le r} \widetilde{Q}_N(f,\boldsymbol{\alpha}_j,\boldsymbol{v}_j)
  \qquad\text{and}\qquad
  A_{N,d,r} = \frac{1}{r}\sum_{j=1}^{r} \widetilde{Q}_N(f,\boldsymbol{\alpha}_j,\boldsymbol{v}_j).
\]

Throughout we take $r = 21$ and $N \in \{2^6, 2^8, 2^{10}, 2^{12}, 2^{14}\}$, and consider dimensions $d \in \{2, 5, 10\}$ in Section~\ref{sec:results} and $d = 16$ in Section~\ref{sec:searchvssample}. The generators are drawn from the three pools, $W^{(1)}_{60}, W^{(2)}_{5,5}$ and $W^{(3)}_{20,20}$ introduced in Section \ref{sec:search} above. Hereafter, we write $W^{(1)}, W^{(2)}$ and $W^{(3)}$ for brevity. 

\paragraph{Test functions.}
We report results for three test functions with integrals $I(f)=0$ which come as a subset of the collection of test functions used in \cite{confidenceintervalspierreart2023} and \cite{vLEC26a}:
\begin{itemize}
  \item MC2: $f(\bm u) = -1+(d-1)^{-d} \prod_{j=1}^d (d-u_j)$;
  \item Bernoulli4: $f(\bm u)= -1+\prod_{j=1}^d [1+\frac{1}{j}(30u_j^2(1-u_j)^2-1)]$;
  \item RidgeJohnsonSU: $f(\bm u)= -\eta+F^{-1}(d^{-0.5}\sum_{j=1}^d u_j)$ where $F$ is the CDF of the Johnson’s SU distribution with parameters $\gamma= \delta= \lambda= 1$ and $\xi= 0$, and $\eta$ is the mean of that distribution.
\end{itemize}

\begin{figure}[t]
  \centering
  \includegraphics[width=\textwidth]{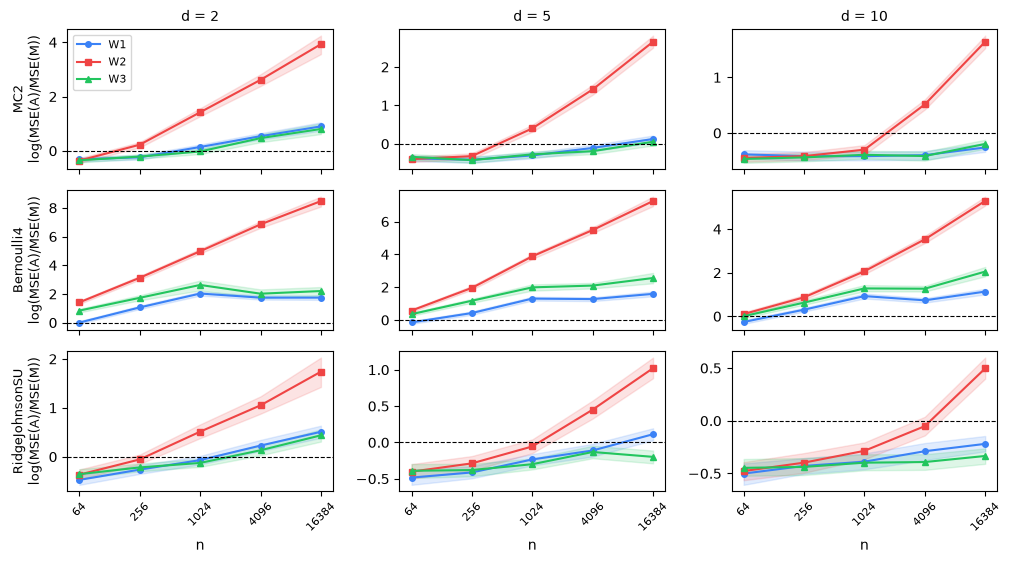}
  \caption{Log ratio of mean squared errors, $\log(\mathrm{MSE}(A)/\mathrm{MSE}(M))$, against $N$ for the MC2, Bernoulli4 and RidgeJohnsonSU test functions (rows) in dimensions $d = 2, 5, 10$ (columns). Shaded bands are $95\%$ bootstrap confidence intervals. \textit{Positive values are interpreted as the median having smaller MSE than the mean average}; The dashed line marks equal error.}
  \label{fig:logratio}
\end{figure}

\subsection{Median versus Mean}\label{sec:results}

Figure~\ref{fig:logratio} reports the log ratio $\log(\mathrm{MSE}(A)/\mathrm{MSE}(M))$, so positive values indicate that the median is more accurate than the mean.

With $W^{(2)}$, the median outperforms the mean for most combinations of test function, dimension and sample size. The advantage grows steadily with $n$: the log ratio increases approximately linearly in $\log N$, which indicates that the median attains a faster rate of convergence rather than merely a smaller constant. As we discuss below, this advantage arises mainly from a deterioration of the mean under $W^{(2)}$. The gain is smaller in higher dimensions, and the sample size at which the median overtakes the mean increases with $d$; for MC2, for instance, the crossover moves from roughly $N \approx 250$ at $d = 2$ to $N \approx 2000$ at $d = 10$.

The median is less beneficial over the mean for $W^{(1)}$ and $W^{(3)}$. For MC2 and RidgeJohnsonSU both give only modest improvements at $d = 2$, and at $d = 10$ the median does not improve on the mean over the range of $n$ considered. In these cases the log ratio settles close to $\log(2/\pi) \approx -0.45$, the asymptotic efficiency loss of the sample median relative to the sample mean for normally distributed data. The same level is observed for all three pools at the smallest sample size, $N = 2^6$. This suggests that under $W^{(1)}$ and $W^{(3)}$ the $r$ individual estimates are approximately normally distributed, so the mean is already efficient and the median offers no additional protection. Bernoulli4 is the exception: there the median improves on the mean for all three pools and all dimensions once $N \geq 2^8$, with $W^{(3)}$ consistently ahead of $W^{(1)}$.

\begin{figure}[t]
  \centering
  \includegraphics[width=\textwidth]{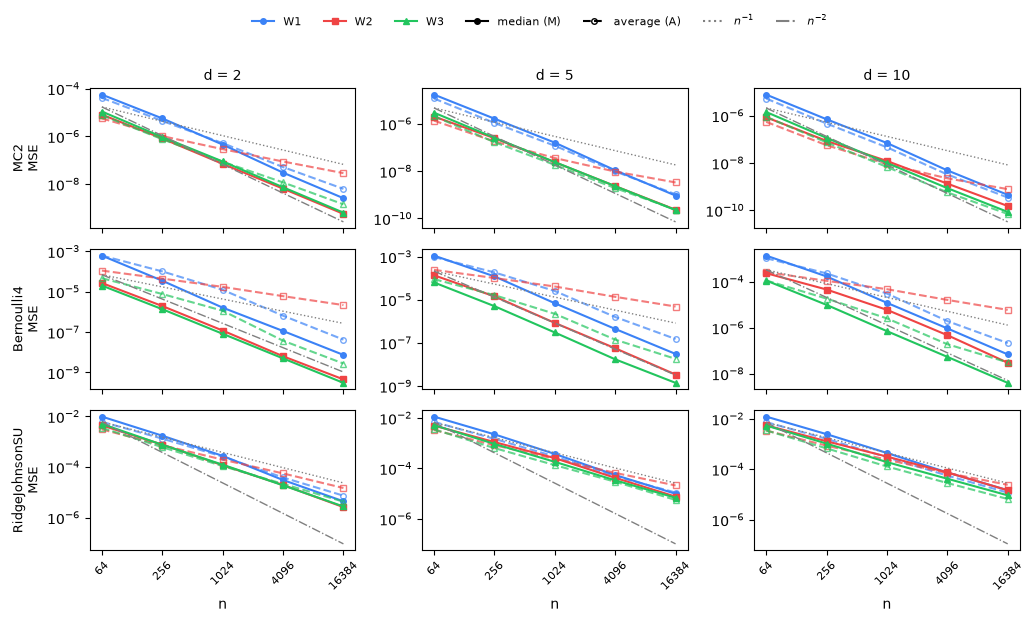}
  \caption{Mean squared error against $N$ for the same test functions (rows) and dimensions (columns) as Fig.~\ref{fig:logratio}. Solid lines with filled markers show the median $M$ and dashed lines with open markers the mean $A$. Grey reference lines show the rates $n^{-1}$ and $n^{-2}$. Both axes are logarithmic.}
  \label{fig:convergence}
\end{figure}

Figure~\ref{fig:convergence} shows the mean squared errors themselves and clarifies the source of these gains. For MC2 and Bernoulli4 the median converges at a rate close to $n^{-2}$ under all three pools. The mean achieves a similar rate under $W^{(1)}$ and $W^{(3)}$, but under $W^{(2)}$ it converges markedly more slowly, at roughly $n^{-1}$ or worse for Bernoulli4. The large log ratios for $W^{(2)}$ therefore reflect a loss of rate by the mean rather than good performance by the median: occasional poor generators drawn from $W^{(2)}$ produce outlying estimates that dominate the average, whereas the median is robust to them. In absolute terms, $W^{(3)}$ combined with the median attains the lowest or near-lowest MSE in every panel for MC2 and Bernoulli4, and is up to an order of magnitude more accurate than $W^{(2)}$ with the median for Bernoulli4 at $d = 5$ and $d = 10$. 

The heavy-tailed RidgeJohnsonSU behaves differently. All estimators and pools converge at a rate only slightly faster than the Monte Carlo rate in every dimension, with little separation between them. Without a fast-converging regime there are no outlying estimates for the median to suppress, thus small gains are observed for this function.

\subsection{Search versus sample}\label{sec:searchvssample}

\begin{figure}[t]
  \centering
  \includegraphics[width=\textwidth]{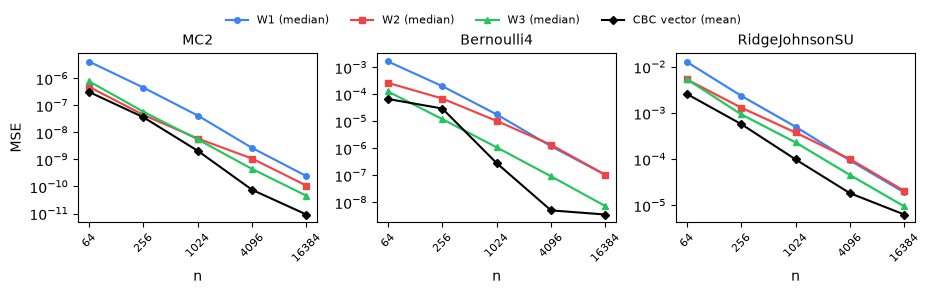}
  \caption{Mean squared error against $N$ in dimension $d = 16$ for the median of $r = 21$ randomly drawn generators from pools and for the average of $r = 21$ independently shifted copies of the CBC vector of Section 5. All estimators use $rN$ function evaluations.}
  \label{fig:cbc}
\end{figure}

Our final experiment compares the two strategies for choosing generators discussed in this paper: sampling them at random and taking the median, and searching for a single good generator. For the latter we use the vector $\boldsymbol{\alpha}^*$ obtained in Section 5 by a CBC search over $W^{(1)}_{400}$ minimizing the worst-case error criterion (6) with weights $\gamma_j = 1/j^2$.

The results are shown in Fig.~\ref{fig:cbc}. For MC2 and RidgeJohnsonSU the CBC vector attains the lowest MSE at every sample size, by a factor of roughly $2$ to $5$ relative to the best median estimator, which among the pools, $W^{(3)}$ is consistently the closest competitor to the CBC vector (and $W^{(3)}$ the furthest).

\section{Conclusion}

In this work, we have investigated two approaches to the selection of generating vectors for Kronecker sequences. For the first, we established probabilistic worst-case error bounds for median-based estimators attaining a convergence rate of $\mathcal{O}(N^{-s+\varepsilon})$ without prior knowledge of the smoothness $s$ of the integrand. For the second, we adapted the component-by-component construction to Kronecker sequences by reducing the computational cost of evaluating the worst-case error criterion.

Our numerical results demonstrate that the median is particularly beneficial when the pool of generating vectors contains occasional poor choices, but also highlight that the choice of pool itself remains important. Furthermore, the median-based approach can achieve performance comparable to that of a carefully constructed generating vector without incurring the associated search cost. An interesting direction for future work is therefore the systematic design of pools of Kronecker generators, bridging the two approaches considered in this work.

\subsubsection*{Acknowledgments.} The authors thank Fred J. Hickernell for several useful discussions during the preparation of this manuscript. NK also thanks Toby Nixon for assisting with the numerical computations contained in Section 6. CL wishes to thank Zhihao Liu for the search experiments in Section 5.

\newcommand{\etalchar}[1]{$^{#1}$}
\def\Ignore#1{}\def\notesupp#1{}\providecommand{\HickernellFJ}{Hickernell\xspace}

\end{document}